\documentclass[11pt,reqno]{amsart}
\usepackage[a4paper,textwidth=155mm,textheight=235mm,centering]{geometry}
\usepackage[T1]{fontenc}
\usepackage{lmodern,amssymb,mathtools}
\usepackage[expansion=false]{microtype}
\usepackage{xcolor}
\definecolor{deepblue}{RGB}{24,60,100}
\usepackage[colorlinks=true,linkcolor=deepblue,citecolor=deepblue,
urlcolor=deepblue,bookmarksnumbered=true]{hyperref}
\hypersetup{pdftitle={Finite-time blowup for the focusing mass-critical NLS with negative energy},
	pdfsubject={Nonlinear dispersive equations},pdfauthor={Xuan Liu}}
\newtheorem{theorem}{Theorem}[section]
\newtheorem{lemma}[theorem]{Lemma}
\newcommand{\dt}{\,dt}
\numberwithin{equation}{section}
\newcommand{\Rd}{\mathbb R^d}
\newcommand{\dx}{\,dx}

\begin{document}
	
	\title[Negative energy and finite-time blowup for the mass-critical NLS]
	{Finite-time blowup for the focusing mass-critical NLS with negative energy}
	\author{Xuan Liu}
	\address{School of Mathematics, Hangzhou Normal University,
		Hangzhou 311121, China}
	\email{liuxuan95@hznu.edu.cn}
	\date{}
	
	\begin{abstract}
		We prove that every $H^1(\Rd)$ solution of the focusing mass-critical
		nonlinear Schr\"odinger equation with negative energy blows up in
		finite time in both time directions.   No radial symmetry or finite
		variance is required.
	\end{abstract}
	
	\maketitle
	\markboth{Xuan Liu}
	{Negative energy and finite-time blowup for the mass-critical NLS}

	\section{Introduction}\label{sec:intro}
	
	We consider the focusing mass-critical nonlinear Schr\"odinger equation
	\begin{equation}\label{eq:nls}
		i\partial_tu+\Delta u+|u|^{4/d}u=0,\qquad
		u(0)=u_0\in H^1(\Rd),\qquad d\geq1.
	\end{equation}
By the local theory in~\cite[Chapter~4]{Caz}, each $u_0\in H^1(\Rd)$
gives rise to a unique maximal solution
$u\in C((-T_-,T_+);H^1(\Rd))$, which conserves the mass
$\|u(t)\|_2^2$ and the energy
\[
E(u(t))=\frac12\int_{\Rd}|\nabla u(t)|^2\dx
-\frac{d}{2(d+2)}\int_{\Rd}|u(t)|^{2+4/d}\dx.
\]
	
	For initial data of finite variance, Glassey~\cite{Glassey} showed
	that negative energy forces finite-time blowup in both time directions.
Indeed, if $xu_0\in L^2(\Rd)$, then the variance remains finite
throughout the lifespan and satisfies
	\begin{equation}\label{eq:glassey}
		\frac{d^2}{dt^2}\int_{\Rd}|x|^2|u(t,x)|^2\dx=16E(u_0).
	\end{equation}
	When $E(u_0)<0$, the variance is a quadratic polynomial with negative
	leading coefficient and can remain nonnegative only on a bounded
	time interval.
	
	A natural question is whether the same conclusion holds without the
	finite variance assumption. Ogawa and Tsutsumi~\cite{OT1,OT} answered
	this question affirmatively in dimension one and for radial data in
	higher dimensions.  For nonradial data in
	dimensions $d\geq2$, Merle and Rapha\"el~\cite[Theorem~3]{MerleRaphael}
	proved, under a spectral assumption, that negative energy forces
	finite-time blowup when the mass is slightly above the
	ground-state mass.
	
	In this note, we show that negative energy alone forces finite-time
	blowup for general $H^1(\Rd)$ data in every dimension.
	
	\begin{theorem}\label{thm:main}
		Let $d\geq1$ and let $u_0\in H^1(\Rd)$ satisfy $E(u_0)<0$.
		Then the corresponding solution of \eqref{eq:nls} blows up
		in finite time in both time directions. More precisely,
		$T_\pm<\infty$ and
		\[
		\lim_{t\uparrow T_+}\|\nabla u(t)\|_2
		=\lim_{t\downarrow -T_-}\|\nabla u(t)\|_2=\infty.
		\]
	\end{theorem}
	
	\subsection*{Strategy of the proof}
For general $H^1$ data, the variance in \eqref{eq:glassey} may be
infinite. Following Ogawa and Tsutsumi~\cite{OT1,OT}, we localize
Glassey's argument in space. More precisely, for $R>0$, we replace
$|x|^2$ by a bounded radial weight $a_R$ to be chosen below and
define the localized variance
\[
V_R(t)=\int_{\Rd}a_R(x)|u(t,x)|^2\dx.
\]

The main difficulty is to control the nonlinear error introduced
by localization. We estimate its time integral under the assumption
that the mass outside the ball of radius $R$ remains small.
We then use $V_R$ itself to verify this assumption while keeping
$R$ fixed.

We begin by specifying the properties required of $a_R$.
Writing $r=|x|$, we require
	\begin{equation}\label{eq:weight-bounds}
		\begin{gathered}
			a_R(x)=|x|^2\quad (r\leq R),\qquad
			R^2\leq a_R(x)\lesssim R^2\quad (r>R),\\
			|\nabla a_R|\lesssim R,\qquad
			|\Delta^2a_R|\lesssim R^{-2}\mathbf{1}_{\{r>R\}}.
		\end{gathered}
	\end{equation}
	These bounds ensure that $V_R$ is finite and controls the exterior
	mass. Indeed, by conservation of mass,
	\begin{equation}\label{eq:exterior-mass}
		R^2\int_{|x|>R}|u(t,x)|^2\dx
		\leq V_R(t)\lesssim R^2\|u_0\|_2^2.
	\end{equation}
	
	For $r>0$, write $\partial_r u=(x/r)\cdot\nabla u$. Separating the
	radial and tangential derivatives in the localized virial identity
	and using conservation of energy, we obtain
	(see Section~\ref{subsec:identities})
	\begin{equation}\label{eq:energy}
		\begin{aligned}
			V_R''(t)
			&=16E(u_0)-4\int_{\Rd}(2-\partial_r^2a_R)|\partial_r u|^2\dx\\
			&\quad-4\int_{\Rd}\left(2-\frac{\partial_r a_R}{r}\right)
			\bigl(|\nabla u|^2-|\partial_r u|^2\bigr)\dx\\
			&\quad+\frac4{d+2}\int_{\Rd}(2d-\Delta a_R)|u|^{2+4/d}\dx
			-\int_{\Rd}\Delta^2a_R|u|^2\dx.
		\end{aligned}
	\end{equation}
	All four integrands vanish for $r\leq R$. By \eqref{eq:weight-bounds},
	the exterior mass controls the last term.  
	
	If $\partial_r^2a_R\leq2$ and $\partial_r a_R/r\leq2$,
	both the radial and tangential kinetic terms are nonpositive.
	However, the same conditions imply
	\[
	2d-\Delta a_R
	=(2-\partial_r^2a_R)
	+(d-1)\left(2-\frac{\partial_r a_R}{r}\right)\geq0,
	\]
	so that the nonlinear error is nonnegative.
	
	Our strategy is to use the radial kinetic term to control
	this error after integration in time. To this end, we choose
	$a_R$ so that the two terms have comparable weights.
	More precisely, we seek a common weight $w_R\geq0$ such that
	\begin{equation}\label{eq:virial-bounds}
		2-\frac{\partial_r a_R}{r}\geq0,\qquad
		w_R\leq2-\partial_r^2a_R\leq2d-\Delta a_R\lesssim w_R.
	\end{equation}
	Discarding the nonpositive tangential term in \eqref{eq:energy}
	and using \eqref{eq:weight-bounds} and \eqref{eq:virial-bounds},
	we obtain
	\begin{equation}\label{eq:virial-ineq}
		\begin{aligned}
			V_R''(t)
			&\leq16E(u_0)-4\|\sqrt{w_R}\,\partial_r u(t)\|_2^2
			+C\int_{\Rd}w_R|u|^{2+4/d}\dx
			+\frac C{R^2}\int_{|x|>R}|u(t,x)|^2\dx.
		\end{aligned}
	\end{equation}

Let $I$ be a compact subinterval of the lifespan satisfying
\begin{equation}\label{eq:assumptions}
	|I|\leq R^2,\qquad
	\sup_{t\in I}\|u(t)\|_{L^2(|x|>R)}\leq\eta
\end{equation}
for some sufficiently small $\eta>0$.
The time integral of the last term in \eqref{eq:virial-ineq}
is then bounded by $C\eta^2|I|/R^2\leq C\eta^2$.
To control the nonlinear term, we establish in
Lemma~\ref{lem:pressure} the following exterior spacetime
estimate for the weight $w_R$ chosen below
\[
\int_I\int_{\Rd}w_R|u|^{2+4/d}\dx\dt
\lesssim\eta^{2+4/d}
+\frac{\eta^{1+4/d}}R
\int_I\|\sqrt{w_R}\,\partial_r u(t)\|_2\dt.
\]
Suppose now that $E(u_0)<0$ and that \eqref{eq:assumptions}
holds on $[0,t]$. Integrating \eqref{eq:virial-ineq} over
$[0,t]$ and using Young's inequality to absorb the term
linear in $\|\sqrt{w_R}\,\partial_r u\|_2$ into the negative
radial kinetic term, we obtain
\[
V_R'(t)-V_R'(0)\leq-16|E(u_0)|t+C\eta^2.
\]
Since \eqref{eq:assumptions} holds on every subinterval
$[0,s]\subseteq[0,t]$, a second integration gives
\[
V_R(t)+8|E(u_0)|t^2
\leq V_R(0)+\bigl(V_R'(0)+C\eta^2\bigr)t.
\]

The key observation is that the two terms on the left
control precisely the quantities in \eqref{eq:assumptions}.
Fix $\eta$ and suppose that their sum first reaches
$\eta^2R^2$ at time $t_*$. Then \eqref{eq:exterior-mass}
bounds the exterior $L^2$ norm by $\eta$ throughout
$[0,t_*]$, while the quadratic term gives $t_*=O(R)$.
Thus both conditions in \eqref{eq:assumptions} hold on
$[0,t_*]$ for sufficiently large $R$. On the other hand,
since $V_R(0)=o(R^2)$ and $V_R'(0)=o(R)$, the above
quadratic bound gives
\[
\eta^2R^2
=V_R(t_*)+8|E(u_0)|t_*^2
\leq V_R(0)+\bigl(|V_R'(0)|+C\eta^2\bigr)t_*
=o(R^2),
\]
a contradiction. Hence, for any fixed sufficiently large
$R$, the sum stays below $\eta^2R^2$ throughout the
forward lifespan. Since $V_R\geq0$, this forces
$T_+<\infty$. Time reversal gives $T_-<\infty$.

	\subsection*{The exterior estimate and the choice of weights}
	
We now turn to the exterior spacetime estimate in
Lemma~\ref{lem:pressure}.  A  natural first step is to apply
Strichartz estimates to $\zeta u$, where $\zeta$ is a smooth
radial cutoff vanishing for $r\leq R$ and equal to one for
$r\geq2R$. This allows us to estimate the contribution from
$r\geq2R$. However, the nonlinear error also involves the
annulus $R<r<2R$. To account for this region, we consider
a family of nested exterior regions and set
\begin{equation}\label{eq:exterior-integral}
	P_\delta(J)=\int_J\int_{|x|>(1+\delta)R}|u|^{2+4/d}\dx\dt,
	\qquad 0\leq\delta\leq1,\quad J\subseteq I.
\end{equation}

For each $0<\delta\leq1$, we translate and rescale a fixed
smooth cutoff in the radial variable to obtain a function
$\zeta$ satisfying
\begin{equation}\label{eq:zeta}
	\mathbf{1}_{\{r>(1+\delta)R\}}\leq\zeta(x)
	\leq\mathbf{1}_{\{r>(1+\delta/2)R\}}.
\end{equation}
Its derivatives are supported in the annulus
$\delta/2\leq r/R-1\leq\delta$ and, by scaling, satisfy
\begin{equation}\label{eq:zeta-derivatives}
	|\partial_r\zeta|\lesssim\frac1{R\delta},\qquad
	|\Delta\zeta|\lesssim\frac1{R^2\delta^2}.
\end{equation}
	Applying Strichartz estimates to $\zeta u$ on suitable subintervals
	of $I$ and summing, we obtain
	\begin{equation}\label{eq:exterior-recursion}
		P_\delta(I)\lesssim\eta^{2+4/d}
		+\eta^{4/d}P_{\delta/2}(I)
		+\eta^{1+4/d}\int_I\|[\Delta,\zeta]u(t)\|_2\dt.
	\end{equation}
The term involving $P_{\delta/2}(I)$  arises because the localized
nonlinearity $\zeta|u|^{4/d}u$ need not vanish in the
transition annulus. Since $\zeta$ is radial, the commutator
in the last term takes the form
\begin{equation}\label{eq:commutator}
	[\Delta,\zeta]u
	=2(\partial_r\zeta)\partial_r u+(\Delta\zeta)u.
\end{equation}
 
As $\delta\downarrow0$, the transition annulus becomes
narrower, and the bounds in \eqref{eq:zeta-derivatives}
grow like $\delta^{-1}$ and $\delta^{-2}$, respectively.
To compensate for these losses, we average $P_\delta(I)$
against the measure $m\delta^{m-1}\,d\delta$, where $m>0$
is to be chosen below. This leads us to consider the weight
	\[
	w_R(x)=\min\left\{\left(\frac rR-1\right)_+^m,1\right\}
	=m\int_0^1\delta^{m-1}\mathbf{1}_{\{r>(1+\delta)R\}}\,d\delta.
	\]
	By Tonelli's theorem,
	\begin{equation}\label{eq:layers}
		\int_I\int_{\Rd}w_R|u|^{2+4/d}\dx\dt
		=m\int_0^1\delta^{m-1}P_\delta(I)\,d\delta.
	\end{equation}
Thus it suffices to bound $\delta^{m-1}P_\delta(I)$ uniformly
in $\delta$. To determine $m$, we multiply
\eqref{eq:exterior-recursion} by $\delta^{m-1}$ and examine
the commutator term. On the support of the derivatives
of $\zeta$,
\[
\sqrt{w_R(x)}=\left(\frac rR-1\right)^{m/2}
\geq\left(\frac{\delta}{2}\right)^{m/2}.
\]
	Using \eqref{eq:assumptions}, \eqref{eq:zeta-derivatives} and
	\eqref{eq:commutator}, we obtain
	\begin{equation}\label{eq:comm}
		\begin{aligned}
			\delta^{m-1}\|[\Delta,\zeta]u(t)\|_2
			&\lesssim_m
			\frac{\delta^{m-1}}{R\delta}\delta^{-m/2}
			\|\sqrt{w_R}\,\partial_r u(t)\|_2
			+\frac{\eta\delta^{m-1}}{R^2\delta^2}\\
			&=\frac{\delta^{m/2-2}}R
			\|\sqrt{w_R}\,\partial_r u(t)\|_2
			+\frac{\eta\delta^{m-3}}{R^2}.
		\end{aligned}
	\end{equation}
The bound in \eqref{eq:comm} is uniform in $0<\delta\leq1$
provided that $m\geq4$. We therefore choose $m=4$ and set
	\begin{equation}\label{eq:profiles}
		w_R(x)=
		\begin{cases}
			0, & r\leq R,\\[2pt]
			\displaystyle\left(\frac rR-1\right)^4, & R<r<2R,\\[4pt]
			1, & r\geq2R.
		\end{cases}
	\end{equation}

It remains to control the term involving $P_{\delta/2}(I)$
in \eqref{eq:exterior-recursion}. For an arbitrary $\delta$,
this integral may be much larger than $P_\delta(I)$.
However, \eqref{eq:layers} with $m=4$ shows that it suffices
to bound the maximum of $\delta^3P_\delta(I)$. At a maximizing
scale, the two exterior integrals are comparable.
Indeed, choose $0<\rho\leq1$ such that
\[
\rho^3P_\rho(I)=\max_{0\leq\delta\leq1}\delta^3P_\delta(I).
\]
Bounding the integrand in \eqref{eq:layers} by its maximum
and comparing the values at $\rho/2$ and $\rho$, we obtain
	\begin{equation}\label{eq:comparison}
		\int_I\int_{\Rd}w_R|u|^{2+4/d}\dx\dt\leq4\rho^3P_\rho(I),
		\qquad P_{\rho/2}(I)\leq8P_\rho(I).
	\end{equation}
	The first inequality reduces the problem to bounding
	$\rho^3P_\rho(I)$. The second allows us to absorb the term
	involving $P_{\rho/2}(I)$ for sufficiently small $\eta$.
	
In Section~\ref{sec:exterior}, we prove the recursive estimate
\eqref{eq:exterior-recursion} used above and deduce
Lemma~\ref{lem:pressure}. In Section~\ref{sec:virial},
we combine this lemma with the localized virial inequality
\eqref{eq:virial-ineq} to prove Theorem~\ref{thm:main}.
Finally, in Appendix~\ref{subsec:weight}, we construct
a virial weight $a_R$ satisfying \eqref{eq:weight-bounds}
and \eqref{eq:virial-bounds} for the choice of $w_R$
in \eqref{eq:profiles}.

\section{An exterior spacetime estimate}\label{sec:exterior}

\begin{lemma}\label{lem:pressure}
	Let $R>0$ and let $w_R$ be given by \eqref{eq:profiles}.
	There exists $\eta_0\in(0,1]$ such that if $I$ is a compact
	subinterval of the lifespan and
	\begin{equation}\label{eq:small}
		|I|\leq R^2,\qquad
		\sup_{t\in I}\|u(t)\|_{L^2(|x|>R)}\leq\eta,\qquad
		0<\eta\leq\eta_0,
	\end{equation}
	then
	\begin{equation}\label{eq:pressure}
		\int_I\int_{\Rd}w_R|u|^{2+4/d}\dx\dt
		\lesssim\eta^{2+4/d}
		+\frac{\eta^{1+4/d}}R
		\int_I\|\sqrt{w_R}\,\partial_r u(t)\|_2\dt,
	\end{equation}
	where the constants depend only on $d$.
\end{lemma}

\begin{proof}
	We first prove \eqref{eq:exterior-recursion}. Fix $0<\delta\leq1$
	and let $\zeta$ be the cutoff in \eqref{eq:zeta}.
	By \eqref{eq:nls},
	\begin{equation}\label{eq:cutoff}
		(i\partial_t+\Delta)(\zeta u)
		=-\zeta|u|^{4/d}u+[\Delta,\zeta]u.
	\end{equation}
For any subinterval $J=[t_j,t_{j+1}]\subseteq I$, applying the
diagonal Strichartz estimate to \eqref{eq:cutoff} and using
\eqref{eq:zeta} and \eqref{eq:small}, we obtain
\begin{equation}\label{eq:strichartz}
	\begin{aligned}
		P_\delta(J)^{\frac{d}{2(d+2)}}
		&\leq\|\zeta u\|_{L_{t,x}^{2+4/d}(J\times\Rd)}\\
		&\lesssim\|\zeta u(t_j)\|_2
		+\|\zeta|u|^{4/d}u\|_{L_{t,x}^{2(d+2)/(d+4)}(J\times\Rd)}
		+\int_J\|[\Delta,\zeta]u(t)\|_2\dt\\
		&\leq\eta+P_{\delta/2}(J)^{\frac{d+4}{2(d+2)}}
		+\int_J\|[\Delta,\zeta]u(t)\|_2\dt.
	\end{aligned}
\end{equation}

To make each of the last two terms at most $\eta$, we partition
$I$ into finitely many consecutive intervals $J$ such that
\begin{equation}\label{eq:divide}
	P_{\delta/2}(J)+\eta\int_J\|[\Delta,\zeta]u(t)\|_2\dt
	\leq\eta^2,
\end{equation}
with equality except possibly on the last interval.

Since $\eta\leq1$, it follows from \eqref{eq:strichartz}
and \eqref{eq:divide} that
$P_\delta(J)\lesssim\eta^{2+4/d}$ on each $J$.  Summing over $J$ and using equality in \eqref{eq:divide}
on all but possibly the last interval, we obtain
	\[
	P_\delta(I)\lesssim\eta^{2+4/d}
	\left(1+\frac{P_{\delta/2}(I)}{\eta^2}
	+\frac1\eta\int_I\|[\Delta,\zeta]u(t)\|_2\dt\right),
	\]
	which proves \eqref{eq:exterior-recursion}.
	
We now choose a single scale for the entire interval $I$ to
control the term involving $P_{\delta/2}(I)$. By dominated
convergence, $\delta\mapsto\delta^3P_\delta(I)$ is continuous
on $[0,1]$. Since it is nonnegative and vanishes at zero,
we may choose $0<\rho\leq1$ such that
	\[
	\rho^3P_\rho(I)=\max_{0\leq\delta\leq1}\delta^3P_\delta(I).
	\]
	Taking $\delta=\rho$ in \eqref{eq:exterior-recursion} and using
	$P_{\rho/2}(I)\leq8P_\rho(I)$ from \eqref{eq:comparison}, we obtain
	\begin{equation}\label{eq:rec}
		P_\rho(I)\leq C\eta^{2+4/d}+8C\eta^{4/d}P_\rho(I)
		+C\eta^{1+4/d}\int_I\|[\Delta,\zeta]u(t)\|_2\dt.
	\end{equation}
	Choosing $\eta_0$ so that $8C\eta_0^{4/d}\leq1/2$, we absorb
	the middle term into the left-hand side of \eqref{eq:rec}.
	
	Multiplying the resulting estimate by $\rho^3$ and using
	\eqref{eq:comparison} and \eqref{eq:comm} with $m=4$, we obtain
	\[
	\begin{aligned}
		\int_I\int_{\Rd}w_R|u|^{2+4/d}\dx\dt
		&\leq4\rho^3P_\rho(I)\\
		&\lesssim\rho^3\eta^{2+4/d}
		+\eta^{1+4/d}\int_I\rho^3\|[\Delta,\zeta]u(t)\|_2\dt\\
		&\lesssim\eta^{2+4/d}
		\left(\rho^3+\frac{\rho|I|}{R^2}\right)
		+\frac{\eta^{1+4/d}}R
		\int_I\|\sqrt{w_R}\,\partial_r u(t)\|_2\dt.
	\end{aligned}
	\]
	Since $\rho\leq1$ and $|I|\leq R^2$, this proves
	\eqref{eq:pressure}.
\end{proof}

 \section{The localized virial argument}\label{sec:virial}
 
\subsection{A quadratic upper bound under \eqref{eq:small}}
\label{subsec:identities}

Let $w_R$ be given by \eqref{eq:profiles} and let $a_R$ be
the radial weight constructed in Appendix~\ref{subsec:weight},
satisfying \eqref{eq:weight-bounds} and \eqref{eq:virial-bounds}.

In this subsection, we establish a quadratic upper bound for
the localized variance $V_R$. More precisely, if
\eqref{eq:small} holds on $[0,t]$ for some $0\leq t<T_+$, then
\begin{equation}\label{eq:quadratic}
	V_R(t)-8E(u_0)t^2
	\leq V_R(0)+\bigl(V_R'(0)+C\eta^2\bigr)t,
\end{equation}
where $C$ depends only on $d$.  As in the formula obtained by integrating \eqref{eq:glassey}
twice, the coefficient of $t^2$ is $8E(u_0)$. Localization
introduces only the linear error term $C\eta^2t$. 
 
To prove \eqref{eq:quadratic}, we recall the standard virial
identities for $V_R$ (see, e.g., \cite[Section~7.4]{Caz}) 
 \begin{align}
 	V_R'(t)
 	&=2\int_{\Rd}\partial_j a_R\,
 	\operatorname{Im}(\bar u\,\partial_j u)\dx,
 	\label{eq:first}\\
 	V_R''(t)
 	&=4\int_{\Rd}\partial_{jk}a_R\,
 	\partial_j u\,\partial_k\bar u\dx
 	-\frac4{d+2}\int_{\Rd}\Delta a_R|u|^{2+4/d}\dx
 	-\int_{\Rd}\Delta^2a_R|u|^2\dx,
 	\label{eq:second}
 \end{align}
 where repeated indices are summed from $1$ to $d$.
 
 Since $a_R$ is radial, differentiating
 $\partial_j a_R=(x_j/r)\partial_r a_R$ gives
 \[
 \partial_{jk}a_R\,\partial_j u\,\partial_k\bar u
 =\partial_r^2a_R|\partial_r u|^2
 +\frac{\partial_r a_R}{r}
 \bigl(|\nabla u|^2-|\partial_r u|^2\bigr).
 \]
 Substituting this decomposition into \eqref{eq:second}
 and using conservation of energy,
 \[
 8\int_{\Rd}|\nabla u|^2\dx
 -\frac{8d}{d+2}\int_{\Rd}|u|^{2+4/d}\dx
 =16E(u(t))=16E(u_0),
 \]
 we obtain \eqref{eq:energy}. The bounds
 \eqref{eq:weight-bounds} and \eqref{eq:virial-bounds}
 then yield \eqref{eq:virial-ineq}.
 
 Integrating \eqref{eq:virial-ineq} over $[0,t]$ and using
 \eqref{eq:small} and \eqref{eq:pressure}, we obtain
 \begin{equation}\label{eq:increment}
 	\begin{aligned}
 		&V_R'(t)-V_R'(0)-16E(u_0)t\\
 		&\quad\leq C\eta^{2+4/d}+C\eta^2\frac{t}{R^2}
 		+\int_0^t\left(
 		\frac{C\eta^{1+4/d}}{R}
 		\|\sqrt{w_R}\,\partial_r u(s)\|_2
 		-4\|\sqrt{w_R}\,\partial_r u(s)\|_2^2
 		\right)\,ds\\
 		&\quad\leq C\eta^{2+4/d}
 		+C\bigl(\eta^2+\eta^{2+8/d}\bigr)\frac{t}{R^2}
 		\leq C\eta^2,
 	\end{aligned}
 \end{equation}
where we used Young's inequality in the second step to absorb
the linear term into the negative quadratic term, and
$t\leq R^2$ and $\eta\leq1$ in the last step.

The estimate \eqref{eq:increment} holds with $t$ replaced
by any $s\in[0,t]$, since \eqref{eq:small} holds on
each subinterval $[0,s]$. Integrating in $s$ from $0$
to $t$ gives \eqref{eq:quadratic}.
 
 \subsection{Proof of Theorem~\ref{thm:main}}\label{subsec:finish}
Assume that $E(u_0)<0$ and fix $0<\eta\leq\eta_0$.
We first consider the forward lifespan.

By \eqref{eq:exterior-mass}, an upper bound on
$V_R(t)+8|E(u_0)|t^2$ controls both the exterior mass
and the time $t$. We claim that for all sufficiently large $R$,
\begin{equation}\label{eq:close}
	V_R(t)+8|E(u_0)|t^2<\eta^2R^2
	\qquad(0\leq t<T_+).
\end{equation}
 
To prove the claim, we first estimate the initial terms
in \eqref{eq:quadratic}. The bounds in \eqref{eq:weight-bounds}
ensure that $a_R/R^2$ and $\nabla a_R/R$ are uniformly bounded.
Both converge pointwise to zero as $R\to\infty$, since
$a_R(x)=|x|^2$ for $|x|\leq R$. By dominated convergence
and \eqref{eq:first},
\begin{equation}\label{eq:initial-bounds}
	V_R(0)=o(R^2),\qquad |V_R'(0)|=o(R)
	\qquad(R\to\infty),
\end{equation}
where we used that $|u_0|^2$ and $|u_0||\nabla u_0|$
belong to $L^1(\Rd)$.
 
 In particular, \eqref{eq:close} holds at $t=0$ for all
 sufficiently large $R$. Suppose that the claim fails for
 arbitrarily large $R$. By continuity, for each such $R$
 there exists a first time $t_*\in(0,T_+)$ such that
 \begin{equation}\label{eq:first-hit}
 	V_R(t_*)+8|E(u_0)|t_*^2=\eta^2R^2.
 \end{equation}
 By the definition of $t_*$ and \eqref{eq:exterior-mass},
 we have
 \[
 \begin{aligned}
 	&R^2\int_{|x|>R}|u(t,x)|^2\dx+8|E(u_0)|t^2\\
 	&\qquad\leq V_R(t)+8|E(u_0)|t^2
 	\leq\eta^2R^2
 	\qquad(0\leq t\leq t_*).
 \end{aligned}
 \]
Bounding the two terms on the left separately gives
\[
\sup_{0\leq t\leq t_*}\|u(t)\|_{L^2(|x|>R)}\leq\eta,
\qquad
t_*\leq\frac{\eta R}{\sqrt{8|E(u_0)|}}=O(R).
\]
In particular, $t_*\leq R^2$ for sufficiently large $R$,
so both conditions in \eqref{eq:small} hold on $[0,t_*]$.
 
 Combining \eqref{eq:first-hit} with \eqref{eq:quadratic} evaluated
 at $t_*$, we obtain
 \[
 \begin{aligned}
 	\eta^2R^2
 	&=V_R(t_*)+8|E(u_0)|t_*^2\\
 	&\leq V_R(0)+\bigl(|V_R'(0)|+C\eta^2\bigr)t_*\\
 	&=o(R^2),
 \end{aligned}
 \]
 where the last step uses \eqref{eq:initial-bounds} and $t_*=O(R)$.
 This contradiction proves the claim \eqref{eq:close}.
 
 Since $V_R(t)\geq0$, it follows from \eqref{eq:close} that
 \[
 T_+\leq\frac{\eta R}{\sqrt{8|E(u_0)|}}<\infty.
 \]
 Applying the same argument to $\overline{u(-t,x)}$ gives
 the corresponding bound for $T_-$. The blowup alternative
 then yields
 \[
 \lim_{t\uparrow T_+}\|\nabla u(t)\|_2
 =\lim_{t\downarrow-T_-}\|\nabla u(t)\|_2=\infty.
 \]
 This completes the proof of Theorem~\ref{thm:main}.\hfill$\square$ 
 
 \appendix 

	 \section{Construction of the virial weight}\label{subsec:weight}
	 
Let $w_R$ be given by \eqref{eq:profiles}. In this appendix,
we construct a radial $C^4$ weight $a_R$ satisfying
\eqref{eq:weight-bounds} and \eqref{eq:virial-bounds}.

We first observe that for any radial $C^2$ weight $a_R$,
the conditions in \eqref{eq:virial-bounds} are equivalent
to the single estimate
\begin{equation}\label{eq:geometry}
	w_R\leq 2-\partial_r^2a_R\lesssim w_R.
\end{equation}

The implication from \eqref{eq:virial-bounds} to
\eqref{eq:geometry} is immediate. Conversely, assume that
\eqref{eq:geometry} holds. Since $\partial_r a_R(0)=0$
and $w_R$ is nondecreasing, we have
\begin{equation}\label{eq:average}
	0\leq 2-\frac{\partial_r a_R(r)}r
	=\frac1r\int_0^r\bigl(2-\partial_s^2a_R(s)\bigr)\,ds
	\approx\frac1r\int_0^r w_R(s)\,ds
	\leq w_R(r).
\end{equation}
Moreover, since
\[
2d-\Delta a_R
=(2-\partial_r^2a_R)
+(d-1)\left(2-\frac{\partial_r a_R}{r}\right),
\]
combining \eqref{eq:geometry} and \eqref{eq:average} gives
\[
w_R\leq 2-\partial_r^2a_R
\leq 2d-\Delta a_R\lesssim w_R.
\]
This proves \eqref{eq:virial-bounds}.

The averaging identity \eqref{eq:average} also suggests how
to choose $a_R$. Indeed, for $R<r\leq2R$, we have
\[
2-\frac{\partial_r a_R(r)}r
\approx\frac1r\int_R^r\left(\frac sR-1\right)^4\,ds
=\frac{R}{5r}\left(\frac rR-1\right)^5
\approx\left(\frac rR-1\right)^5.
\]
Thus $2-\partial_r a_R/r$ must vanish to fifth order at
$r=R$. We also require $\partial_r a_R$ to be integrable
at infinity so that $a_R$ remains bounded. Since
$1-e^{-s}\approx s$ for $0\leq s\leq1$, both requirements
are met by the choice
\begin{equation}\label{eq:profile-a}
	\frac{\partial_r a_R}{r}=2e^{-(r/R-1)_+^5},\qquad
	a_R(x)=\int_0^r2s\,e^{-(s/R-1)_+^5}\,ds.
\end{equation}

By construction, $a_R(x)=r^2$ for $r\leq R$ and
$a_R(x)\geq R^2$ for $r>R$ by monotonicity.
The integrand in \eqref{eq:profile-a} is $C^4$ and decays
rapidly at infinity together with its derivatives up to
order four. Hence $a_1$ is bounded and has bounded continuous
derivatives through order four.
The scaling relation
  $a_R(x)=R^2a_1(x/R)$ 
therefore gives
\[
a_R\lesssim R^2,\qquad |\nabla a_R|\lesssim R,\qquad
|\Delta^2a_R|\lesssim R^{-2}\mathbf{1}_{\{r>R\}}.
\]
This proves \eqref{eq:weight-bounds}.

It remains to verify \eqref{eq:geometry}. Differentiating
\eqref{eq:profile-a}, we obtain
\begin{equation}\label{eq:hess}
	2-\partial_r^2a_R
	=2\left(1-e^{-(r/R-1)_+^5}\right)
	+10\frac rR\left(\frac rR-1\right)_+^4
	e^{-(r/R-1)_+^5}.
\end{equation}
Both terms on the right are nonnegative and vanish for
$r\leq R$.

For $R<r\leq2R$, using $e^{-(r/R-1)^5}\geq e^{-1}$
and $1-e^{-s}\leq s$ for $s\geq0$, we obtain
\[
\frac{10}{e}w_R
\leq 2-\partial_r^2a_R
\leq 2\left(\frac rR-1\right)^5
+20\left(\frac rR-1\right)^4
\lesssim w_R.
\]
For $r\geq2R$, it follows directly from \eqref{eq:hess}
and the exponential decay of the second term that
\[
w_R=1<2(1-e^{-1})
\leq2-\partial_r^2a_R\lesssim1=w_R.
\]
This proves \eqref{eq:geometry} and completes the
construction of $a_R$.
	
	\bigskip
	\noindent\begin{minipage}{\linewidth}
		\textbf{Funding.}
		Xuan Liu is supported by the National Natural Science Foundation of China
		(Grant No.~12501314).
		
		\medskip
	\noindent\textbf{Declaration of AI use.}
During mathematical discussions with the author, \mbox{ChatGPT}
contributed key ideas to the proof of Theorem~\ref{thm:main}.  The author also used \mbox{ChatGPT}
	for editorial revision, \LaTeX{} typesetting, and checks
	of citations and cross-references. The author retains full
	responsibility for the mathematical arguments, results,
	and final text.
	\end{minipage}

\end{document}